\documentclass[10pt,a4paper]{article}
\usepackage[a4paper,textwidth=140mm,top=27mm,bottom=27mm,footskip=12mm]{geometry}
\usepackage{amsmath,amssymb,amsthm}
\usepackage{xcolor}
\usepackage{microtype}
\usepackage[hidelinks]{hyperref}
\hypersetup{pdftitle={An Explicit Global Existence Radius for Navier--Stokes in the Lei--Lin Space}}
\newif\ifrevisionblue
\revisionbluefalse
\definecolor{revisionblue}{RGB}{0,0,0}
\newcommand{\revisioncolor}{\ifrevisionblue\color{revisionblue}\fi}
\newcommand{\rev}[1]{{\revisioncolor #1}}
\newenvironment{revision}{\par\begingroup\revisioncolor}{\par\endgroup}
\definecolor{additionred}{RGB}{0,0,0}
\newcommand{\addition}[1]{{\color{additionred}#1}}
\newenvironment{additions}{\par\begingroup\color{additionred}}{\par\endgroup}
\makeatletter
\renewcommand{\@seccntformat}[1]{%
  \ifnum\value{section}>1 \rev{\csname the#1\endcsname}%
  \else\csname the#1\endcsname\fi\quad}
\makeatother
\newtheorem{theorem}{Theorem}
\newtheorem{lemma}[theorem]{Lemma}
\newtheorem{proposition}[theorem]{Proposition}
\newtheorem*{priorresult}{Theorem}
\theoremstyle{remark}
\newtheorem*{remark}{Remark}
\newcommand{\R}{\mathbb{R}}
\newcommand{\C}{\mathbb{C}}
\newcommand{\X}{\mathcal{X}}
\newcommand{\N}{\mathcal{N}}
\newcommand{\Q}{\mathcal{Q}}
\newcommand{\B}{\mathcal{B}}
\newcommand{\PP}{\mathbb{P}}
\newcommand{\FB}{\dot{\mathcal{F}\mathcal{B}}}
\newcommand{\norm}[1]{\lVert #1\rVert}
\newcommand{\xn}[2]{\norm{#1}_{\X^{#2}}}
\newcommand{\dd}{\,\mathrm{d}}
\newcommand{\diver}{\operatorname{div}}
\newcommand{\doi}[1]{\href{https://doi.org/#1}{doi:#1}}
\newcommand{\arxiv}[1]{\href{https://arxiv.org/abs/#1}{arXiv:#1}}
\title{An Explicit Global Existence Radius for\\Navier--Stokes in the Lei--Lin Space}
\author{\textcolor{additionred}{\textbf{Hui Zhang}\thanks{Corresponding author.}}\\
\textcolor{additionred}{School of Physics and Astronomy, Anqing Normal University}\\
\textcolor{additionred}{Anqing, 246133, Anhui, China}\\[0.65em]
\textcolor{additionred}{\textbf{Qi Liu}}\\
\textcolor{additionred}{School of Mathematics and Statistics, Anqing Normal University}\\
\textcolor{additionred}{Anqing, 246133, Anhui, China}}
\date{}

\begin{document}
\maketitle
\begin{abstract}
\addition{Starting from the Lei--Lin global mild-solution threshold
\(\|u_0\|_{\X^{-1}}<\mu\) \cite{leilin}, we improve the nonlinear-estimate
coefficient for real divergence-free data from \(1\) to \(1/2\) by the
symmetrized Leray multiplier \cite{dascaliuc}, and further to
\(2/(3\sqrt3)\) by a sharp paired-frequency estimate. This yields successive
sufficient global-existence thresholds \(\mu\), \(2\mu\), and
\(3\sqrt3\,\mu/2\), with a unique global mild solution for every datum in
the resulting closed ball.}


\end{abstract}

\section{Introduction and main result}
We consider the unforced incompressible Navier--Stokes equations
\begin{equation}\label{eq:ns}
 \partial_t u-\mu\Delta u+(u\cdot\nabla)u+\nabla\pi=0,\qquad
 \diver u=0,\qquad u(0)=u_0
\end{equation}
on \(\R^3\), with viscosity \(\mu>0\).

\rev{We use the Fourier transform}
\[
 \widehat f(\xi)=(2\pi)^{-3}\int_{\R^3} e^{-ix\cdot\xi}f(x)\dd x,
\]
extended to tempered distributions. With this convention
\(\widehat{fg}=\widehat f*\widehat g\) whenever
\(\widehat f,\widehat g\in L^1(\R^3)\). For \(j\in\{-1,0,1\}\), let
\(\X^j\) consist of the tempered distributions whose Fourier transforms
are represented by locally integrable functions and have finite norm
\begin{equation}\label{eq:norm}
 \xn{f}{j}=\int_{\R^3}|\xi|^j|\widehat f(\xi)|\dd\xi.
\end{equation}

\begin{revision}
For vector-valued \(f\), \(|\widehat f(\xi)|\) denotes the Euclidean
norm of its Fourier transform. The norm of \(\X^{-1}\) is invariant under the
Navier--Stokes rescaling \(u_0(x)\mapsto\lambda u_0(\lambda x)\).

The Fourier normalization fixes the numerical value of each radius. Omitting
the prefactor \((2\pi)^{-3}\) in the transform multiplies every norm in
\eqref{eq:norm}, and hence every threshold expressed in that norm, by
\((2\pi)^3\). We compare all radii using \eqref{eq:norm}.
\end{revision}

\begin{revision}
\begin{priorresult}[Lei and Lin, {\cite[Theorem~1.1]{leilin}}]
Let \(u_0\in\X^{-1}(\R^3)\) be real and divergence-free. If
\(\xn{u_0}{-1}<\mu\), then \eqref{eq:ns} has a unique global mild solution in
\(C([0,\infty);\X^{-1})\cap L^1(0,\infty;\X^1)\).
\end{priorresult}
Lei and Lin use a Fourier convolution with coefficient one, as in their
equation~(2.4). They bound the nonlinear term by \(\xn{u}{0}^2\) and apply
weighted Cauchy--Schwarz:
\end{revision}
\begin{equation}\label{eq:interp}
 \xn{u}{0}^{2}\le \xn{u}{-1}\xn{u}{1}.
\end{equation}

\begin{revision}
\begin{samepage}
The Lei--Lin space belongs to the homogeneous Fourier--Besov scale. On a
dyadic annulus \(|\xi|\simeq 2^j\), the weight \(|\xi|^{-1}\) is comparable
to \(2^{-j}\). Summing over the annuli identifies \(\X^{-1}\), with equivalent
norms, with \(\FB^{-1}_{1,1}\), called the Fourier--Herz space
\(\dot{\mathcal B}^{-1}_{1}\) in \cite{cannonewu}. Cannone and Wu proved
small-data global well-posedness in a larger scale of Fourier--Herz spaces.
\end{samepage}

A different comparison is with the critical space \(\mathrm{BMO}^{-1}\). The estimate
\(\norm{\nabla\Delta^{-1}f}_{L^\infty}\le \xn{f}{-1}\) and the identity
\(f=\diver(\nabla\Delta^{-1}f)\) give \(\X^{-1}\subset \mathrm{BMO}^{-1}\).
The inclusion is strict. The plane wave \(\sin x_1=\partial_1(-\cos x_1)\)
belongs to \(\mathrm{BMO}^{-1}\) because its primitive is bounded, while
its Fourier transform consists of two point masses. Koch and Tataru \cite{kochtataru} proved global well-posedness for small
\(\mathrm{BMO}^{-1}\) data, with an unspecified smallness constant. For related
critical-space results, see \cite{chemin}. Our question concerns the size
of the admissible ball in the fixed norm \eqref{eq:norm}.

For the evolution in \(\X^{-1}\) itself, Z.~Zhang and Yin
\cite[Theorem~1.3]{zhangyin} proved local well-posedness for arbitrary data
and gave a continuation criterion in \(L^2_t\X^0\).
Section~\ref{sec:global} gives a self-contained proof of the local estimates
and the criterion. Bae gave an alternative global argument that also yields
analyticity at positive times. Ambrose, Filho and Lopes \cite{ambrose}
treated the periodic version.

Related results in weighted Fourier spaces include the rotating generalized
Navier--Stokes equations studied by Wang and Wu \cite{wangrot} and the
incompressible magnetohydrodynamics equations studied by H.~Zhang
\cite{zhangmhd}. Regularity criteria involving individual velocity components
were studied by H.~Zhang \cite{zhangreg} and by Wang and Wu \cite{wangreg}.
\end{revision}

The symmetrized Leray multiplier satisfies
\begin{equation}\label{eq:leray}
 |a\odot_\xi b|\le \tfrac12 |a||b|,\qquad \xi\ne0,\quad a,b\in\C^3,
\end{equation}
with optimal factor \(1/2\) \cite[Lemma~2.1]{dascaliuc}; in the notation of
\eqref{eq:symbol}, \(a\odot_\xi b=-iS_\xi(a,b)\).

\begin{revision}
Put
\[
 A(t)=\xn{u(t)}{-1},\qquad B(t)=\xn{u(t)}{1}.
\]
The symmetrized Leray multiplier estimate \eqref{eq:leray}, together with
\eqref{eq:interp}, gives
\begin{equation}\label{eq:half-nonlinear}
 \xn{\N(u)}{-1}
 \le \frac12\xn{u}{0}^{2}
 \le \frac12 A(t)B(t).
\end{equation}
Consequently, the Fourier modulus estimate for \eqref{eq:ns} yields
\begin{equation}\label{eq:half-differential}
 A'(t)+\left(\mu-\frac12A(t)\right)B(t)\le0
 \quad\text{for almost every }t.
\end{equation}
If \(A(0)<2\mu\), integration gives
\begin{equation}\label{eq:twomu-apriori}
 A(t)+\left(\mu-\frac12A(0)\right)
 \int_0^t B(s)\dd s\le A(0).
\end{equation}
In particular,
\[
 \int_0^{T_*}\xn{u(t)}{0}^{2}\dd t
 \le A(0)\int_0^{T_*}B(t)\dd t
 \le\frac{A(0)^2}{\mu-\frac12A(0)}<\infty,
\]
so the continuation criterion of Zhang and Yin
\cite[Theorem~1.3]{zhangyin}, stated below as
Lemma~\ref{lem:continue}, gives global existence.

At the endpoint \(A(0)=2\mu\), the strict form of
\eqref{eq:strict-interp} gives, for almost every \(t\),
\[
 A'(t)+\left(\mu-\frac12A(t)\right)B(t)
 \le -D_1(t),\qquad
 D_1(t):=\frac12\left(A(t)B(t)-\xn{u(t)}{0}^{2}\right),
\]
where \(D_1(t)>0\) whenever \(u(t)\ne0\). Multiplication by the integrating
factor yields
\[
 \frac{\dd}{\dd t}
 \left[e^{-\frac12\int_0^tB(s)\dd s}\bigl(A(t)-2\mu\bigr)\right]
 \le -e^{-\frac12\int_0^tB(s)\dd s}D_1(t).
\]
Since \(A(0)=2\mu>0\), continuity gives \(A(t)>0\) on a sufficiently
short initial interval. The preceding inequality is therefore strict
after integration, so \(A(t)<2\mu\) for positive times in that interval.
Restarting the solution at such a time gives global existence. Hence the
symmetrized multiplier improves the sufficient radius from \(\mu\) to
\(2\mu\).

The same factor \(2\) appears in the \(L^\infty\)-based majorization spaces
\(\mathcal F_h\) of
\cite[Proposition~4.1 and Remark~4.2]{dascaliuc}. The corresponding
improvement in the fixed space \(\X^{-1}\) provides the starting point
for the sharper estimate below.

For real-valued velocities, the identity
\(\widehat u(-q)=\overline{\widehat u(q)}\) allows one to pair the
interactions at the output frequencies \(p+q\) and \(p-q\). The
divergence-free condition supplies the additional orthogonality relations
\[
 p\cdot\widehat u(p)=0,\qquad q\cdot\widehat u(q)=0.
\]
Proposition~\ref{prop:pair} combines these two structural properties and
proves the estimate
\begin{equation}\label{eq:intro-paired}
 |S_{p+q}(a,b)|+|S_{p-q}(a,b)|
 \le C_*W(p,q)|a||b|,
 \qquad C_*=\frac{2}{3\sqrt3}<\frac12,
\end{equation}
for \(p\cdot a=q\cdot b=0\), where
\[
 W(p,q)=\frac12\left(\frac{|p|}{|q|}+\frac{|q|}{|p|}\right).
\]
After integration in the Fourier variables, Proposition~\ref{prop:norm}
gives
\begin{equation}\label{eq:sharp-nonlinear-intro}
 \xn{\N(u)}{-1}\le C_*A(t)B(t).
\end{equation}
The corresponding differential inequality is
\begin{equation}\label{eq:sharp-differential-intro}
 A'(t)+\bigl(\mu-C_*A(t)\bigr)B(t)\le0.
\end{equation}
It follows that the sufficient radius is
\[
 R_\mu=\frac{\mu}{C_*}=\frac{3\sqrt3}{2}\mu>2\mu.
\]
For \(A(0)<R_\mu\), the resulting a priori estimate is
\begin{equation}\label{eq:sharp-apriori-intro}
 A(t)+\bigl(\mu-C_*A(0)\bigr)\int_0^tB(s)\dd s\le A(0).
\end{equation}
The strict inequality in Proposition~\ref{prop:norm} also includes the
endpoint \(A(0)=R_\mu\), as established in the proof of
Theorem~\ref{thm:main}.
\end{revision}

We formulate the evolution in the mild sense. A solenoidal function
\(u\in C([0,T];\X^{-1})\cap L^1(0,T;\X^1)\) is called a mild solution of
\eqref{eq:ns} if it satisfies
\begin{equation}\label{eq:mild}
 u(t)=e^{\mu t\Delta}u_0-\int_0^t e^{\mu(t-s)\Delta}\N(u(s))\dd s.
\end{equation}

\begin{samepage}
\begin{theorem}\label{thm:main}
Let
\[
 C_*=\frac{2}{3\sqrt3},\qquad R_\mu=\frac{\mu}{C_*}.
\]
Every real, divergence-free \(u_0\in\X^{-1}\) with \(\xn{u_0}{-1}\le R_\mu\)
gives a unique global mild solution
\[
 u\in C([0,\infty);\X^{-1})\cap L^1(0,\infty;\X^1).
\]
The function \(t\mapsto \xn{u(t)}{-1}\) is nonincreasing. If
\(\xn{u_0}{-1}<R_\mu\), then for all \(t\ge0\),
\begin{equation}\label{eq:apriori}
 \xn{u(t)}{-1}+
 \bigl(\mu-C_*\xn{u_0}{-1}\bigr)\int_0^t \xn{u(s)}{1}\dd s\le\xn{u_0}{-1}.
\end{equation}
If \(\xn{u_0}{-1}=R_\mu\), then \(\xn{u(t)}{-1}<R_\mu\) for every \(t>0\).
For each datum in the closed ball, the solution map is locally Lipschitz
from a neighborhood in the real solenoidal subspace of \(\X^{-1}\) into
\(L^\infty(0,\infty;\X^{-1})\cap L^1(0,\infty;\X^1)\).
\end{theorem}
\end{samepage}

\begin{remark}
If \(\xn{\N(u)}{-1}\le CAB\), then
\[
 A'(t)+\bigl(\mu-CA(t)\bigr)B(t)\le0.
\]
The Lei--Lin estimate corresponds to \(C=1\); the symmetrized Leray
multiplier gives \(C=\tfrac12\), while the paired-frequency estimate gives
\(C=C_*=\tfrac{2}{3\sqrt3}\). These yield the successive sufficient radii
\(\mu\), \(2\mu\), and \(R_\mu=3\sqrt3\,\mu/2\), respectively. The endpoint
\(R_\mu\) is included because the integrated estimate in
Proposition~\ref{prop:norm} is strict for every nonzero velocity.
\end{remark}

\section[Fourier estimates and analytic tools]{\addition{Fourier Estimates and Analytic Tools}}
\label{sec:estimates}\label{sec:tools}
\begin{additions}
\paragraph{Fourier structure and interpolation.}
If \(u\) is real-valued and divergence-free, its Fourier transform
\(a(\xi)=\widehat u(\xi)\) satisfies
\begin{equation}\label{eq:tool-structure}
 a(-\xi)=\overline{a(\xi)},\qquad \xi\cdot a(\xi)=0
 \quad\text{for almost every }\xi\in\R^3.
\end{equation}
The first identity permits reflection of one input frequency, while the
second gives the orthogonality constraints in Proposition~\ref{prop:pair}.
Thus the paired-frequency estimate uses both the reality and the solenoidal
structure of the velocity field.

For \(v\in\X^{-1}\cap\X^1\), set \(f(\xi)=|\widehat v(\xi)|\). The
Cauchy--Schwarz inequality gives
\[
 \xn{v}{0}^{2}
 =\left(\int_{\R^3}
       (|\xi|^{-1}f(\xi))^{1/2}(|\xi|f(\xi))^{1/2}\dd\xi\right)^2
 \le \xn{v}{-1}\xn{v}{1},
\]
which is precisely \eqref{eq:interp}. Suppose equality holds and
\(v\ne0\). The equality condition in Cauchy--Schwarz then gives a constant
\(\lambda>0\) such that
\[
 |\xi|^{-1}f(\xi)=\lambda|\xi|f(\xi)
 \quad\text{for almost every }\xi\in\R^3.
\]
Thus \(f\) vanishes almost everywhere outside the sphere
\(\{\,\xi:|\xi|=\lambda^{-1/2}\,\}\). Since this sphere has
three-dimensional Lebesgue measure zero and \(f\in L^1(\R^3)\), it follows
that \(f=0\) almost everywhere, contradicting \(v\ne0\). Hence
\begin{equation}\label{eq:strict-interp}
 \xn{v}{0}^{2}<\xn{v}{-1}\xn{v}{1}
 \qquad(0\ne v\in\X^{-1}\cap\X^1).
\end{equation}

Integrating \eqref{eq:interp} in time yields the corresponding estimate
\begin{equation}\label{eq:tool-time-interp}
 \|v\|_{L^2(0,T;\X^0)}^2
 \le \|v\|_{L^\infty(0,T;\X^{-1})}
      \|v\|_{L^1(0,T;\X^1)}.
\end{equation}

\end{additions}
\addition{\paragraph{Two-frequency symbol estimates.}}

For a real unit vector \(e\), let \(P_e=I-e\otimes e\) and write
\begin{equation}\label{eq:symbol}
 S_e(a,b)=\frac12\bigl((e\cdot a)P_e b+(e\cdot b)P_e a\bigr),
 \qquad a,b\in\C^3.
\end{equation}
For a nonzero \(\xi\) we write \(S_\xi=S_{\xi/|\xi|}\) when \(\xi\) is used as
a frequency. We set \(S_0=0\). The estimate
\begin{equation}\label{eq:half}
 2|S_e(a,b)|\le |a||b|
\end{equation}
follows from Cauchy--Schwarz applied to the two pairs
\((|e\cdot a|,|P_ea|)\) and \((|P_eb|,|e\cdot b|)\).

\begin{lemma}\label{lem:angle}
Let \(p,q\in\R^3\setminus\{0\}\), \(r=|p|\ge s=|q|\) and \(h=|p+q|>0\).
Suppose \(p\cdot a=q\cdot b=0\) for \(a,b\in\C^3\).
If \(h^2\ge r^2-s^2\), then
\begin{equation}\label{eq:angle}
 2|S_{p+q}(a,b)|\le\frac{r\sin\theta}{h}|a||b|,\qquad
 \theta=\angle(p,q).
\end{equation}
\end{lemma}

\begin{proof}
The proof has three steps: pass to a frame adapted to the frequency plane,
write the two components of \(2S_{p+q}(a,b)\) in that frame, and apply
Cauchy--Schwarz in the normal direction.

For collinear \(p,q\), one has \(e\cdot a=e\cdot b=0\) with \(e=(p+q)/h\),
whence \(S_{p+q}(a,b)=0\). For noncollinear \(p,q\), take an orthonormal
frame \((e,w,n)\), with \(w\) in the frequency plane and \(n\) normal to it,
such that
\[
 p=r(\cos\alpha\,e+\sin\alpha\,w),\qquad
 q=s(\cos\beta\,e-\sin\beta\,w),
\]
where \(\alpha,\beta\in(0,\pi)\), \(\alpha+\beta=\theta\).
The constraints \(p\cdot a=q\cdot b=0\) give
\[
 a=a_1(-\sin\alpha\,e+\cos\alpha\,w)+a_2n,\qquad
 b=b_1(\sin\beta\,e+\cos\beta\,w)+b_2n.
\]
\begin{align*}
 2S_{p+q}(a,b)
 &=(-\sin\alpha\,a_1)(\cos\beta\,b_1w+b_2n)
     +(\sin\beta\,b_1)(\cos\alpha\,a_1w+a_2n)\\
 &=\sin(\beta-\alpha)a_1b_1w+
       (-\sin\alpha\,a_1b_2+\sin\beta\,a_2b_1)n.
\end{align*}
Taking the cross and dot products of \(p,q\) with \(e\) yields
\begin{align*}
 (\sin\alpha,\sin\beta)&=\frac{\sin\theta}{h}(s,r),\\
 (\cos\alpha,\cos\beta)&=\frac1h(r+s\cos\theta,s+r\cos\theta),\\
 \sin(\beta-\alpha)&=\sin\beta\cos\alpha-\sin\alpha\cos\beta
                     =\frac{(r^2-s^2)\sin\theta}{h^2}.
\end{align*}
Since \(h^2\ge r^2-s^2\),
\[
 \sin^2(\beta-\alpha)+\sin^2\alpha
 =\frac{\sin^2\theta}{h^2}
 \left(\frac{(r^2-s^2)^2}{h^2}+s^2\right)
 \le\frac{r^2\sin^2\theta}{h^2}=\sin^2\beta.
\]
Cauchy--Schwarz in the \(n\) component gives
\begin{align*}
 4|S_{p+q}(a,b)|^2
 &\le (|b_1|^2+|b_2|^2)
 \bigl[(\sin^2(\beta-\alpha)+\sin^2\alpha)|a_1|^2+
       \sin^2\beta\,|a_2|^2\bigr]\\
 &\le \sin^2\beta\,|a|^2|b|^2.
\end{align*}
\rev{Taking square roots and substituting
\(\sin\beta=r\sin\theta/h\) gives \eqref{eq:angle} in the noncollinear
case. Together with the collinear case above, this proves the lemma.}
\end{proof}

\begin{proposition}\label{prop:pair}
For nonzero \(p,q\), let \(W(p,q)=\tfrac12(|p|/|q|+|q|/|p|)\).
If \(p\cdot a=q\cdot b=0\), then
\begin{equation}\label{eq:pair}
 \frac{|S_{p+q}(a,b)|+|S_{p-q}(a,\overline b)|}{2}
 \le C_*W(p,q)|a||b|.
\end{equation}
The constant \(C_*\) is optimal in \eqref{eq:pair}. Equality for nonzero
inputs requires a smaller-to-larger frequency length ratio of
\(1/\sqrt2\) and orthogonal inputs, \(p\cdot q=0\).
\end{proposition}

\begin{proof}
Let \(H(p,q;a,b)\) denote the left-hand side of \eqref{eq:pair}.
By \eqref{eq:symbol},
\begin{align*}
 S_{q+p}(b,a)&=S_{p+q}(a,b),\\
 S_{q-p}(b,\overline a)&=-S_{p-q}(\overline a,b)
                        =-\overline{S_{p-q}(a,\overline b)},\\
 2H(p,-q;a,\overline b)&=|S_{p-q}(a,\overline b)|+|S_{p+q}(a,b)|
                         =2H(p,q;a,b).
\end{align*}
Thus \(H(q,p;b,a)=H(p,q;a,b)=H(p,-q;a,\overline b)\), and
\(W(q,p)=W(p,-q)=W(p,q)\). We may take \(r=|p|\ge s=|q|\) and
\(c=(p\cdot q)/(rs)\ge0\). The case \(|a||b|=0\) gives \(H=0\). If
\(c=1\), then \(p\pm q\) are parallel to \(p\) or zero, so
\(S_{p+q}(a,b)=S_{p-q}(a,\overline b)=0\). For \(|a||b|>0\) and \(c<1\), put
\begin{gather*}
 \rho=s/r,\qquad h_\pm=|p\pm q|=r(1+\rho^2\pm2\rho c)^{1/2},\\
 g_+=\frac{2|S_{p+q}(a,b)|}{|a||b|},\qquad
 g_-=\frac{2|S_{p-q}(a,\overline b)|}{|a||b|}.
\end{gather*}
Since \(W(p,q)=(1+\rho^2)/(2\rho)\),
\begin{equation}\label{eq:ratio}
 \frac{H(p,q;a,b)}{W(p,q)|a||b|}
 =\frac{\rho}{2(1+\rho^2)}(g_++g_-).
\end{equation}

\emph{Case 1: \(c\le\rho\).} Then \(h_\pm^2\ge r^2-s^2\), so
Lemma~\ref{lem:angle} applies in both directions. With
\(k=2\rho/(1+\rho^2)\le1\), it yields
\[
 \frac{g_++g_-}{2}\le\frac{\sqrt{1-c^2}}{2\sqrt{1+\rho^2}}
 \bigl[(1+kc)^{-1/2}+(1-kc)^{-1/2}\bigr]
 \le\frac{1}{\sqrt{1+\rho^2}}.
\]
For the second inequality, use
\begin{align*}
 \frac{d}{dk}\bigl[(1+kc)^{-1/2}+(1-kc)^{-1/2}\bigr]
 &=\frac c2\bigl[(1-kc)^{-3/2}-(1+kc)^{-3/2}\bigr]\ge0,\\
 \frac{\sqrt{1-c^2}}{2}\bigl[(1+c)^{-1/2}+(1-c)^{-1/2}\bigr]
 &=\frac{\sqrt{1-c}+\sqrt{1+c}}2\le1.
\end{align*}
The resulting upper bound in \eqref{eq:ratio} has derivative
\[
 \frac{d}{d\rho}\frac{\rho}{(1+\rho^2)^{3/2}}
 =\frac{1-2\rho^2}{(1+\rho^2)^{5/2}},
\]
so its unique maximum on \((0,1]\) is \(C_*\) at \(\rho=1/\sqrt2\).

\emph{Case 2: \(c>\rho\).} Use \eqref{eq:half} to bound \(g_-\le1\).
Lemma~\ref{lem:angle} for \(h_+\) gives
\[
 g_+\le\frac{\sqrt{1-c^2}}{\sqrt{1+\rho^2+2\rho c}}
 \le\sqrt{\frac{1-\rho^2}{1+3\rho^2}}\le\frac{1}{1+2\rho^2}.
\]
The last inequality follows from
\[
 (1-\rho^2)(1+2\rho^2)^2
 =1+3\rho^2-4\rho^6.
\]
Moreover,
\[
 1+2\rho^2\ge2\sqrt2\,\rho.
\]
Therefore, by \eqref{eq:ratio},
\[
 \frac{H(p,q;a,b)}{W(p,q)|a||b|}
 \le\frac{\rho}{2(1+\rho^2)}
 \left(1+\frac{1}{1+2\rho^2}\right)
 =\frac{\rho}{1+2\rho^2}
 \le\frac{1}{2\sqrt2}<C_*.
\]
For sharpness take \(p=e_1\), \(q=e_2/\sqrt2\), \(a=e_3\), and \(b=e_1\),
with \(e_1,e_2,e_3\) the standard basis of \(\R^3\).
With \(e_\pm=(p\pm q)/|p\pm q|\), one has
\begin{align*}
 &e_\pm\cdot a=0,\qquad e_\pm\cdot b=\sqrt{2/3},\qquad
 P_{e_\pm}a=a,\qquad \overline b=b,\\
 &S_{p\pm q}(a,b)=\tfrac12\sqrt{2/3}\,a,\qquad
 W(p,q)=\frac{3}{2\sqrt2},\\
 &\frac{H(p,q;a,b)}{W(p,q)|a||b|}
 =\frac{\tfrac12\sqrt{2/3}}{3/(2\sqrt2)}=C_*.\qedhere
\end{align*}
\end{proof}

\addition{\paragraph{Integrated Fourier norm estimate.}}
\rev{We now integrate the paired estimate against the Fourier transforms.
The equality condition in Proposition~\ref{prop:pair} will make the
resulting norm inequality strict.}

\begin{proposition}\label{prop:norm}
For real, divergence-free \(u\in\X^{-1}\cap\X^1\),
\begin{equation}\label{eq:nonlinear}
 \xn{\N(u)}{-1}\le C_*\xn{u}{-1}\xn{u}{1}.
\end{equation}
The inequality is strict whenever \(u\ne0\).
\end{proposition}

\begin{proof}
Set \(a(p)=\widehat u(p)\), \(f(p)=|a(p)|\), and let \(H\) denote the
left-hand side of \eqref{eq:pair}. By \eqref{eq:interp}, \(f\in L^1\).
For \(\xi\ne0\), set \(e=\xi/|\xi|\). Averaging the Fourier convolution
with its substitution \(p\mapsto\xi-p\) gives
\begin{align*}
 \frac{\widehat{\N(u)}(\xi)}{i|\xi|}
 &=\int_{\R^3}(e\cdot a(p))P_e a(\xi-p)\dd p\\
 &=\frac12\int_{\R^3}\bigl[(e\cdot a(p))P_e a(\xi-p)
                  +(e\cdot a(\xi-p))P_e a(p)\bigr]\dd p\\
 &=\int_{\R^3}S_\xi(a(p),a(\xi-p))\dd p .
\end{align*}
Using \(a(-q)=\overline{a(q)}\), one obtains
\begin{align*}
 \xn{\N(u)}{-1}&\le\iint |S_{p+q}(a(p),a(q))|\dd p\dd q\\
                 &=\iint |S_{p-q}(a(p),\overline{a(q)})|\dd p\dd q .
\end{align*}
The average of these two bounds and \eqref{eq:pair} yield
\begin{align*}
 \xn{\N(u)}{-1}&\le\iint H(p,q;a(p),a(q))\dd p\dd q\\
 &\le C_*\iint W(p,q)f(p)f(q)\dd p\dd q
 =C_*\xn{u}{-1}\xn{u}{1}.
\end{align*}
The last identity follows by interchanging \(p,q\) in one term of \(W\)
and factoring the integral. For fixed \(p\ne0\), the equality condition
in Proposition~\ref{prop:pair} implies
\[
 H(p,q;a(p),a(q))=C_*W(p,q)f(p)f(q)>0
 \quad\Longrightarrow\quad |q|\in\{|p|/\sqrt2,\sqrt2\,|p|\}.
\]
The two spheres are null. By Fubini, if \(u\ne0\), then
\[
 \iint \bigl[C_*W(p,q)f(p)f(q)-H(p,q;a(p),a(q))\bigr]\dd p\dd q>0,
\]
since the integrand is positive almost everywhere on
\(\{f>0\}\times\{f>0\}\), a set of positive measure.
\end{proof}

\begin{revision}
\begin{remark}
The example in Proposition~\ref{prop:pair} attains \(C_*\) for a single
frequency pair. For \(f=|\widehat u|\), interchanging \(p\) and \(q\) gives
\begin{equation}\label{eq:weight}
 \iint_{\R^3\times\R^3}W(p,q)f(p)f(q)\dd p\dd q
 =\xn{u}{-1}\xn{u}{1}.
\end{equation}
The equality pairs in \eqref{eq:pair} form a null set, so each nonzero
velocity gives a strict inequality in \eqref{eq:nonlinear}. Whether the
ratios in \eqref{eq:nonlinear} can approach \(C_*\) remains open here.
\end{remark}
\end{revision}


\begin{additions}
\paragraph{Auxiliary analytic estimates.}
The paired-frequency estimate gives the nonlinear bound used in the
a priori argument. The local mild-solution theory and the continuation
step also require a bilinear estimate for the projected nonlinearity and
smoothing bounds for the heat semigroup; we collect these estimates here.

\paragraph{Bilinear estimate for the projected nonlinearity.}
For \(v,w\in\X^0\), define
\[
 \Q(v,w)=\frac12\PP\diver(v\otimes w+w\otimes v).
\]
The symmetrized Leray multiplier bound \eqref{eq:half}, followed by the
Fourier convolution estimate, gives
\begin{equation}\label{eq:tool-bilinear}
 \xn{\Q(v,w)}{-1}
 \le \frac12\xn{v}{0}\xn{w}{0}.
\end{equation}
In particular, the quadratic term satisfies
\(\N(u)=\Q(u,u)\), and hence
\(\xn{\N(u)}{-1}\le\frac12\xn{u}{0}^{2}\).

\paragraph{Heat-semigroup estimates.}
For \(F\in L^1(0,T;\X^{-1})\), let
\[
 \mathcal T_\mu F(t)
 =\int_0^t e^{\mu(t-s)\Delta}F(s)\dd s.
\]
The heat multiplier is contractive on each Fourier-weighted \(L^1\) norm,
so
\[
 \|\mathcal T_\mu F\|_{L^\infty(0,T;\X^{-1})}
 \le \|F\|_{L^1(0,T;\X^{-1})}.
\]
For the smoothing estimate, Tonelli's theorem gives
\[
 \begin{aligned}
 \mu\|\mathcal T_\mu F\|_{L^1(0,T;\X^1)}
 &\le \int_0^T\int_0^t\int_{\R^3}
       \mu|\xi|e^{-\mu(t-s)|\xi|^2}|\widehat F(s,\xi)|
       \dd\xi\dd s\dd t\\
 &\le \int_0^T\int_{\R^3}|\xi|^{-1}|\widehat F(s,\xi)|
       \left(\mu|\xi|^2\int_s^T
       e^{-\mu(t-s)|\xi|^2}\dd t\right)\dd\xi\dd s\\
 &\le \|F\|_{L^1(0,T;\X^{-1})},
 \end{aligned}
\]
where
\[
 \mu|\xi|^2\int_s^T e^{-\mu(t-s)|\xi|^2}\dd t
 =1-e^{-\mu(T-s)|\xi|^2}\le1.
\]
The same estimates hold for the free evolution, with \(F\) replaced by
\(u_0\):
\[
 \|e^{\mu t\Delta}u_0\|_{L^\infty(0,T;\X^{-1})}
 +\mu\|e^{\mu t\Delta}u_0\|_{L^1(0,T;\X^1)}
 \le 2\xn{u_0}{-1}.
\]
Combining these bounds with \eqref{eq:tool-time-interp} yields
\[
 \|\mathcal T_\mu F\|_{L^2(0,T;\X^0)}
 \le \mu^{-1/2}\|F\|_{L^1(0,T;\X^{-1})},\qquad
 \|e^{\mu t\Delta}u_0\|_{L^2(0,\infty;\X^0)}
 \le \mu^{-1/2}\xn{u_0}{-1}.
\]
Finally, for
\[
 \B(v,w)(t)=\int_0^t e^{\mu(t-s)\Delta}\Q(v(s),w(s))\dd s,
\]
\eqref{eq:tool-bilinear} implies the quadratic estimate
\begin{equation}\label{eq:tool-duhamel}
 \|\B(v,w)\|_{L^2(0,T;\X^0)}
 \le \frac{1}{2\sqrt\mu}
      \|v\|_{L^2(0,T;\X^0)}\|w\|_{L^2(0,T;\X^0)}.
\end{equation}
This is the contraction bound underlying the local mild-solution theory.
\end{additions}

\section{Global existence and stability}\label{sec:global}
We first record the local estimates used in the continuation argument.
Let \(\Q(v,w)=\tfrac12\PP\diver(v\otimes w+w\otimes v)\).
By \eqref{eq:half} and convolution,
\begin{equation}\label{eq:bilinear}
 \xn{\Q(v,w)}{-1}\le\tfrac12\xn{v}{0}\xn{w}{0}.
\end{equation}
For \(F\in L^1(0,T;\X^{-1})\), the zero-data heat solution
\(z(t)=\int_0^t e^{\mu(t-s)\Delta}F(s)\dd s\) satisfies
\begin{equation}\label{eq:heat}
 \norm{z}_{L^\infty(0,T;\X^{-1})}\le\norm{F}_{L^1(0,T;\X^{-1})},
 \qquad
 \mu\norm{z}_{L^1(0,T;\X^1)}\le\norm{F}_{L^1(0,T;\X^{-1})}.
\end{equation}
Indeed, for \(s\le t\) the Fourier multiplier is bounded by \(1\), and
\[
 \mu|\xi|^2\int_s^T e^{-\mu(t-s)|\xi|^2}\dd t=1-e^{-\mu(T-s)|\xi|^2}\le1.
\]
The same estimates with \(s=0\) bound the corresponding norms of
\(e^{\mu t\Delta}u_0\) by \(\xn{u_0}{-1}\).
Strong continuity and dominated convergence give \(z\in C([0,T];\X^{-1})\).

On a time interval with left endpoint \(0\), write \(\norm{\cdot}_2\)
for the \(L^2_t\X^0\) norm and set
\[
 \B(v,w)(t)=\int_0^t e^{\mu(t-s)\Delta}\Q(v(s),w(s))\dd s.
\]
By \eqref{eq:interp}, \eqref{eq:bilinear}, and \eqref{eq:heat},
\begin{gather*}
 \norm{z}_2^2\le\norm{z}_{L^\infty_t\X^{-1}}\norm{z}_{L^1_t\X^1}
 \le\mu^{-1}\norm{F}_{L^1_t\X^{-1}}^2,\\
 \norm{\B(v,w)}_2\le(2\sqrt\mu)^{-1}\norm{v}_2\norm{w}_2,\qquad
 \norm{e^{\mu t\Delta}u_0}_{L^2(0,\infty;\X^0)}\le\mu^{-1/2}\xn{u_0}{-1}.
\end{gather*}
Fix \(0<d<\sqrt\mu/2\). Take \(T>0\) with
\(\norm{e^{\mu t\Delta}u_0}_{L^2(0,T;\X^0)}<d\), which also holds for
nearby data at the same \(T\). For \(\Phi(v)=e^{\mu t\Delta}u_0-\B(v,v)\)
and \(\norm{v}_2,\norm{w}_2\le2d\),
\begin{align*}
 \norm{\Phi(v)}_2&\le d+\frac{(2d)^2}{2\sqrt\mu}\le2d,\\
 \norm{\Phi(v)-\Phi(w)}_2&\le\frac{\norm{v}_2+\norm{w}_2}{2\sqrt\mu}
 \norm{v-w}_2\le\frac{2d}{\sqrt\mu}\norm{v-w}_2 .
\end{align*}
The contraction gives a local solution. For two fixed points from nearby
data \(u_0,v_0\),
\[
 \left(1-\frac{2d}{\sqrt\mu}\right)\norm{u-v}_2
 \le\norm{e^{\mu t\Delta}(u_0-v_0)}_2\le\mu^{-1/2}\xn{u_0-v_0}{-1}.
\]
The mild formula and \eqref{eq:heat} give the corresponding bounds in
\(C([0,T];\X^{-1})\cap L^1(0,T;\X^1)\). Reality and solenoidality
are preserved. For solutions \(v,w\) with common initial value on an
interval \(I\), the same difference estimate gives
\[
 \norm{v-w}_{L^2(I;\X^0)}\le
 \frac{\norm{v}_{L^2(I;\X^0)}+\norm{w}_{L^2(I;\X^0)}}{2\sqrt\mu}
 \norm{v-w}_{L^2(I;\X^0)}.
\]
Subdividing \(I\) so the coefficient is less than one gives uniqueness.

We close the section with the continuation criterion used in the proof
of Theorem~\ref{thm:main}. This criterion is due to Zhang and Yin
\cite[Theorem~1.3]{zhangyin}; we include a proof in the present setting
for completeness.

\begin{lemma}\label{lem:continue}
Let \(u\) be the mild solution of \eqref{eq:mild} on \([0,T_*)\) with
maximal time \(T_*\). If
\begin{equation}\label{eq:continue}
 \int_0^{T_*}\xn{u(t)}{0}^2\dd t<\infty,
\end{equation}
then \(T_*=\infty\).
\end{lemma}

\begin{proof}
By \eqref{eq:bilinear},
\[
 \int_0^{T_*}\xn{\N(u(t))}{-1}\dd t
 \le\tfrac12\int_0^{T_*}\xn{u(t)}{0}^2\dd t<\infty.
\]
\begin{revision}
Suppose \(T_*<\infty\), and put \(S(t)=e^{\mu t\Delta}\) and
\(F(s)=\N(u(s))\). Subtracting the two mild formulas for
\(0<t_1<t_2<T_*\) gives
\begin{align*}
 u(t_2)-u(t_1)={}&[S(t_2)-S(t_1)]u_0\\
 &-\int_0^{t_1}[S(t_2-s)-S(t_1-s)]F(s)\dd s\\
 &-\int_{t_1}^{t_2}S(t_2-s)F(s)\dd s .
\end{align*}
The first term tends to zero in \(\X^{-1}\) as
\(t_1,t_2\uparrow T_*\), by strong continuity of the semigroup.
For the middle term, extend the integrand by zero to \(s>t_1\).
For almost every fixed \(s<T_*\), strong continuity gives
\[
 [S(t_2-s)-S(t_1-s)]F(s)\longrightarrow0
 \quad\text{in }\X^{-1},
\]
and the norm is bounded by \(2\xn{F(s)}{-1}\). Since
\(F\in L^1(0,T_*;\X^{-1})\), the Bochner dominated convergence theorem
therefore yields
\[
 \left\|
 \int_0^{t_1}[S(t_2-s)-S(t_1-s)]F(s)\dd s
 \right\|_{\X^{-1}}\longrightarrow0.
\]
The last term satisfies
\[
 \left\|
 \int_{t_1}^{t_2}S(t_2-s)F(s)\dd s
 \right\|_{\X^{-1}}
 \le\int_{t_1}^{t_2}\xn{F(s)}{-1}\dd s
 \longrightarrow0.
\]
It follows that \(u(t)\) is Cauchy in \(\X^{-1}\) as \(t\uparrow T_*\).
Hence
\[
 u(t)\longrightarrow u_*\quad\text{in }\X^{-1}
\]
for some real, solenoidal \(u_*\in\X^{-1}\).

Passing to the limit in \eqref{eq:mild} gives
\begin{equation}\label{eq:restart-data}
 u_*=S(T_*)u_0-\int_0^{T_*}S(T_*-s)F(s)\dd s.
\end{equation}
Estimate \eqref{eq:heat} and the free heat estimate also give
\(u\in L^1(0,T_*;\X^1)\). We may therefore start the local solution at
\(T_*\) with datum \(u_*\). The semigroup identity joins its mild formula
to the one on \([0,T_*]\), extending \(u\) beyond \(T_*\) and contradicting
maximality.
\end{revision}
\end{proof}

\begin{proof}[Proof of Theorem~\ref{thm:main}]
Set \(A(t)=\xn{u(t)}{-1}\), \(B(t)=\xn{u(t)}{1}\) and
\(D(t)=C_*A(t)B(t)-\xn{\N(u(t))}{-1}\).
On compact time intervals of existence, \(\mu\Delta u,\N(u)\in L^1_t\X^{-1}\).
Thus \(u\in W^{1,1}_t\X^{-1}\), and by Fubini \(\widehat u(t,\xi)\) is
absolutely continuous in \(t\) for almost every \(\xi\).
At points where \(\widehat u\ne0\),
\[
 \partial_t|\widehat u|+\mu|\xi|^2|\widehat u|
 =-\frac{\operatorname{Re}\bigl(\widehat{\N(u)}
               \cdot\overline{\widehat u}\bigr)}{|\widehat u|}
 \le|\widehat{\N(u)}|.
\]
On the zero set of \(\widehat u\), \(\partial_t|\widehat u|=0\) almost
everywhere. Integration with weight \(|\xi|^{-1}\) gives
\begin{equation}\label{eq:deficit}
 A'(t)+\bigl(\mu-C_*A(t)\bigr)B(t)\le-D(t)
 \qquad\text{for almost every }t .
\end{equation}
Proposition~\ref{prop:norm} gives \(D\ge0\), and \(D>0\) almost everywhere
on \(\{t\mid u(t)\ne0\}\). Set
\[
 E(t)=\exp\left(-C_*\int_0^tB(s)\dd s\right).
\]
Multiplying \eqref{eq:deficit} by \(E(t)\) and using
\(C_*R_\mu=\mu\), we obtain
\begin{align*}
 \frac{d}{dt}\bigl[E(t)(A(t)-R_\mu)\bigr]&\le-E(t)D(t),\\
 E(t)(A(t)-R_\mu)&\le A(0)-R_\mu-\int_0^t E(s)D(s)\dd s\le0.
\end{align*}
Hence \(A(t)\le R_\mu\) and \(A'\le0\). If \(A(0)<R_\mu\),
\begin{align*}
 A(t)+(\mu-C_*A(0))\int_0^t B(s)\dd s&\le A(0),\\
 \int_0^{T_*}\xn{u(t)}{0}^2\dd t&\le A(0)\int_0^{T_*}B(t)\dd t
 \le\frac{A(0)^2}{\mu-C_*A(0)}<\infty.
\end{align*}
These give \eqref{eq:apriori} and global existence by \eqref{eq:continue}.

If \(A(0)=R_\mu\), continuity gives \(A(t)>0\) on \([0,t_1]\) for some
\(t_1>0\) in the interval of existence. Hence
\[
 E(t)(A(t)-R_\mu)\le-\int_0^t E(s)D(s)\dd s<0\qquad(0<t\le t_1).
\]
Restarting at \(t_1\) gives global existence and, by monotonicity,
\(A(t)\le A(t_1)<R_\mu\) for \(t\ge t_1\).

For stability, fix one datum in the closed ball and choose \(t_1>0\) in
its contraction interval with \(A(t_1)<R_\mu\). The contraction argument
provides solutions on \([0,t_1]\) for all nearby real solenoidal data,
with a uniform \(L^2_t\X^0\) bound there. By continuity at \(t_1\), their
norms at \(t_1\) are bounded by \(R_\mu-\delta\) for some \(\delta>0\).
The estimate \eqref{eq:apriori} applied from \(t_1\) gives global
existence and a uniform \(L^2(0,\infty;\X^0)\) bound in that neighborhood.
For two of these solutions \(u,v\), put \(w=u-v\). By
\(\N(u)-\N(v)=\Q(u+v,w)\), the modulus estimate,
\eqref{eq:bilinear}, and \eqref{eq:interp} give
\begin{align*}
 \frac{d}{dt}\xn{w}{-1}+\mu\xn{w}{1}
 &\le\tfrac12(\xn{u}{0}+\xn{v}{0})
              \bigl(\xn{w}{-1}\xn{w}{1}\bigr)^{1/2}\\
 &\le\frac{\mu}{2}\xn{w}{1}
   +\frac{(\xn{u}{0}+\xn{v}{0})^2}{8\mu}\xn{w}{-1}.
\end{align*}
Set \(K(t)=(\xn{u(t)}{0}+\xn{v(t)}{0})^2/(8\mu)\) and
\(J(t)=e^{-\int_0^t K(s)\dd s}\). Then
\[
 J(t)\xn{w(t)}{-1}+\frac{\mu}{2}\int_0^t J(s)\xn{w(s)}{1}\dd s
 \le\xn{w(0)}{-1}.
\]
Since \(J(t)\ge e^{-\norm{K}_{L^1(0,\infty)}}>0\) uniformly in the chosen
neighborhood, this gives the Lipschitz bound in both global time norms.
\end{proof}

Proposition~\ref{prop:pair} identifies the optimal constant for a single
pair of reflected frequency interactions, and Theorem~\ref{thm:main} turns
that constant into a sufficient radius for the full evolution.
\rev{The optimal constant in the integrated inequality \eqref{eq:nonlinear}
and the maximal radius for global existence remain separate open questions
in this argument.}

\end{document}